\ifdefined\kanjiskip
  \documentclass[dvipdfm,12pt]{amsart}
\else
  \documentclass[12pt]{amsart}
\fi

\usepackage{amsmath,amssymb,amsthm} 
\usepackage{mathtools} 
\usepackage{stmaryrd} 
\usepackage{mathcomp} 
\usepackage{type1cm} 
\SetSymbolFont{stmry}{bold}{U}{stmry}{m}{n}
\usepackage{bm} 
\usepackage{geometry} 

\usepackage{graphicx} 
\PassOptionsToPackage{table}{xcolor} 


\ifdefined\kanjiskip
  \usepackage{ascmac} 
\fi
\usepackage{framed} 
\usepackage[normalem]{ulem} 
\usepackage{cancel} 
\usepackage{enumitem} 
\ifdefined\kanjiskip
  \usepackage{pxrubrica} 
\fi

\usepackage{float} 
\usepackage[all]{xy} 
\usepackage{tikz} 
\usetikzlibrary{intersections,calc,arrows.meta}

\usepackage{tcolorbox} 
\tcbuselibrary{skins,breakable} 

\usepackage{longtable} 

\usepackage[hidelinks]{hyperref} 
\ifdefined\kanjiskip
  \usepackage{pxjahyper}
\fi
 
\usepackage{arydshln}

\allowdisplaybreaks[2] 

\DeclareMathOperator{\Nor}{Nor}

\newcommand{\Z}{\mathbb{Z}} 
\newcommand{\Q}{\mathbb{Q}}

\newcommand{\QB}{\overline{\mathbb{Q}}} 
 
\newcommand{\C}{\mathbb{C}}

\renewcommand{\phi}{\varphi}

\renewcommand{\O}{\mathcal{O}} 
\let\oldH\H 
\renewcommand{\H}{\mathcal{H}}

\newtheorem{Theorem}{Theorem}[section] 
 
\newtheorem{Lemma}[Theorem]{Lemma}

\newtheorem{Fact}[Theorem]{Fact} 
\theoremstyle{definition}

\newtheorem*{aiusestatement}{AI use statement}
\theoremstyle{plain}

\numberwithin{equation}{section}
\newlength{\housepen}
\newcommand{\house}[1]{\mathord{\mathpalette\houseaux{#1}}}
\newcommand{\houseaux}[2]{%
  \begingroup
  \mathsurround=0pt
  \settowidth{\housepen}{$#1\mkern.72mu$}%
  \tikz[baseline=(H.base)]{%
    \node[inner sep=0pt,outer sep=0pt] (H) {%
      $#1\vphantom{\lvert}$%
      \vbox{\kern2.5\housepen
        \hbox{$#1\mkern4.5mu #2\mkern4.5mu$}}%
    };
    \draw[line width=\housepen,line join=miter,line cap=butt]
      (H.south west) -- (H.north west) --
      (H.north east) -- (H.south east);
  }%
  \endgroup
}

\title{The distribution of Julia Robinson numbers}
\author{Masao Okazaki}
\date{}

\begin{document}
\begin{abstract}
We answer the 1959 question of Julia Robinson.
\end{abstract}
\maketitle

\section{Introduction}

Let $\QB$ be the algebraic closure of $\Q$ in $\C$.
The \emph{house} of $x\in\QB$ is $\house{x}=\max_{\sigma:\Q(x)\hookrightarrow\C}|\sigma(x)|$.
Vidaux and Videla \cite{VV2} introduced the \emph{Northcott number} for the Weil height.
For the house, we use \cite[Definition 1]{PTW}.
For $S\subseteq\QB$, put
\[
 \Nor_{\house{\cdot}}(S)=\inf\{t>0:\#\{x\in S:\house{x}<t\}=\infty\},
 \qquad \inf\varnothing=\infty.
\]

Let $K$ be a subfield of $\QB$ and $\O_K$ its ring of integers.
We call $K$ totally real if all conjugates of its elements are real.
An element of $\O_K$ is totally positive if all its conjugates lie in $(0,\infty)$.
Let $\O_K^+$ be the set of such elements.
For $t>0$, put $\O_K(t)=\{x\in\O_K^+:\house{x}<t\}$.
Thus $\O_K(t)$ consists of the elements of $\O_K$ with all conjugates in $(0,t)$.
If $K$ is totally real, its \emph{Julia Robinson number} (see \cite{VV1} and \cite{VV2}) is
\[
 \Nor_{\house{\cdot}}(\O_K^+)=\inf\{t>0:\#\O_K(t)=\infty\}.
\]

Our main theorem is the following.
\begin{Theorem}\label{thm:main}
We have
\[
 \bigl\{\Nor_{\house{\cdot}}(\O_K^+)\mid
 K\subseteq\QB,\ [K:\Q]=\infty,\ K\text{ is totally real}\bigr\}
 =[4,\infty].
\]
This equality still holds if we require $K/\Q$ to be Galois.
For each real number $T\geq4$, there are two such Galois extensions $K_1$ and $K_2$ of $\Q$ with
\[
 \Nor_{\house{\cdot}}(\O_{K_1}^+)
 =\Nor_{\house{\cdot}}(\O_{K_2}^+)=T,
 \qquad
 \#\O_{K_1}(T)=\infty,
 \qquad
 \#\O_{K_2}(T)<\infty.
\]
\end{Theorem}

The 1959 question of Julia Robinson \cite[Problem 5]{Rob} can be stated as follows (see \cite[Problem 1.1]{VV3}).
If a totally real field $K$ has finite Julia Robinson number $T$, is $\O_K(T)$ always infinite?
Theorem \ref{thm:main} gives a negative answer for every $T\geq4$.
Vidaux and Videla \cite[Question 1.5]{VV1} asked which real numbers occur as Julia Robinson numbers of rings of totally real algebraic integers (see \cite[p.2]{VV3} and \cite[p.2]{PTW}).
Gillibert and Ranieri \cite[Theorem 8.8]{GR} obtained infinitely many values in $(4,\infty)$.

Pazuki, Technau, and Widmer \cite[Theorem 1(a), (b)]{PTW} used the whole ring $\O_K$.
For each $T>1$, they found fields $K_1$ and $K_2$, not necessarily totally real, with
\[
 \begin{gathered}
 \Nor_{\house{\cdot}}(\O_{K_1})
 =\Nor_{\house{\cdot}}(\O_{K_2})=T,
 \\
 \#\{x\in\O_{K_1}:\house{x}<T\}=\infty,
 \qquad
 \#\{x\in\O_{K_2}:\house{x}<T\}<\infty.
 \end{gathered}
\]

\section{Completely split primes}\label{sec:split}

Let $E$ be a number field.
Write $E^{\mathrm{gal}}$ for its Galois closure over $\Q$.
Let $P(E)$ be the set of rational primes that split completely in $E$.
Thus $p\in P(E)$ if and only if $p\O_E$ is a product of $[E:\Q]$ distinct prime ideals.

\begin{Fact}[{\cite[Lemma 14.1 and its proof]{Pra}}]\label{fact:split}
Let $EH$ be the compositum of two number fields $E$ and $H$.
Then
\[
 P(E^{\mathrm{gal}})=P(E),\qquad P(EH)=P(E)\cap P(H).
\]
\end{Fact}

\begin{Fact}[{\cite[Theorem 14.1]{Pra}, see also \cite[Chapter VIII, Section 4, pp.167--168]{Lan}}]\label{fact:density}
Let $E/\Q$ be a finite Galois extension.
Then
\[
 \lim_{r\to1^+}\frac{\displaystyle\sum_{p\in P(E)}p^{-r}}{\log(1/(r-1))}
 =\frac{1}{[E:\Q]}.
\]
\end{Fact}

Let $F/\Q$ be a finite Galois extension.
We use Fact \ref{fact:density} twice.
First, $\sum_{p\in P(F)}p^{-r}$ tends to infinity as $r\to1^+$.
Since $\log p=\int_1^p dx/x\geq(p-1)/p$, we have
\begin{equation}\label{eq:sum}
 p^{-r}<\frac{1}{p}\leq\frac{\log p}{p-1}\quad(r>1).
 \qquad\text{Hence}\qquad
 \sum_{p\in P(F)}\frac{\log p}{p-1}=\infty.
\end{equation}
Second, let $E/\Q$ be a finite Galois extension with $F\subsetneq E$.
Since $EF=E$, Fact \ref{fact:split} gives $P(E)=P(E)\cap P(F)\subseteq P(F)$.
Subtracting the two limits in Fact \ref{fact:density}, we get
\begin{equation}\label{eq:diff}
 \lim_{r\to1^+}\frac{\displaystyle\sum_{p\in P(F)\setminus P(E)}p^{-r}}{\log(1/(r-1))}
 =\frac{1}{[F:\Q]}-\frac{1}{[E:\Q]}>0.
\end{equation}
Thus $P(F)\setminus P(E)$ is infinite.
Indeed, a finite sum in the numerator would give the limit $0$.

For a finite set $S$ of rational primes, put
\[
 B(S)=4\prod_{p\in S}p^{1/(p-1)},\qquad
 A_S(t)=\{x\in\O_{\QB}(t):S\subseteq P(\Q(x))\}\quad(t>0).
\]

\begin{Fact}[{\cite[Example 2.7]{Rum}}]\label{fact:rumely}
Let $[a,b]$ be a closed real interval.
Consider the algebraic integers $x$ with all conjugates in $[a,b]$ and $S\subseteq P(\Q(x))$.
There are infinitely many such $x$ if $b-a>B(S)$ and only finitely many if $b-a<B(S)$.
\end{Fact}

It follows that
\begin{equation}\label{eq:interval}
 t<B(S)\ \Longrightarrow\ \#A_S(t)<\infty,\qquad
 t>B(S)\ \Longrightarrow\ \#A_S(t)=\infty.
\end{equation}
Indeed, in the first case we apply Fact \ref{fact:rumely} to $[0,t]$.
In the second case we apply it to a closed interval in $(0,t)$ of length greater than $B(S)$.

If $S\subseteq P(F)$, then $S\subseteq P(\Q(x))$ for all $x\in F$ by Fact \ref{fact:split}.
Thus $\O_F(t)\subseteq A_S(t)$.
Since $\log(B(S)/4)=\sum_{p\in S}(\log p)/(p-1)$, we can choose such an $S$ with $B(S)>t$ by \eqref{eq:sum}.
Thus $\O_F(t)$ is finite by \eqref{eq:interval}.

\section{Construction of the fields}

\begin{Lemma}\label{lem:step}
Let $F/\Q$ be a finite totally real Galois extension and let $4\leq s<u$.
There is a finite totally real Galois extension $L/\Q$ containing $F$ such that
\[
 \O_L(s)=\O_F(s),\qquad \O_L(u)\setminus F\ne\varnothing.
\]
\end{Lemma}

\begin{proof}
We first choose a finite set $S\subseteq P(F)$ with $s<B(S)<u$.
Start with $S=\varnothing$, so $B(S)=4\leq s$.
Add the primes $p\in P(F)$ with $p^{1/(p-1)}<u/s$ in increasing order.
Since $p^{1/(p-1)}\to1$, only finitely many primes of $P(F)$ fail this condition.
By \eqref{eq:sum}, $B(S)$ will exceed $s$.
Stop the first time this happens.
The previous value was at most $s$, so now $B(S)<s(u/s)=u$.

Among all finite sets $S\subseteq P(F)$ with $s<B(S)<u$, choose one for which $\#A_S(s)$ is least.
This is possible by \eqref{eq:interval}.
We claim that $A_S(s)\subseteq F$.
Suppose that $y\in A_S(s)\setminus F$.
Then $E=F\Q(y)^{\mathrm{gal}}$ is Galois over $\Q$ and strictly contains $F$.
By Fact \ref{fact:split}, $P(E)=P(F)\cap P(\Q(y))$.
Thus by \eqref{eq:diff},
\[
 P(F)\setminus P(\Q(y))=P(F)\setminus P(E)
 \quad\text{is infinite}.
\]
Choose $p$ in this set so large that $B(S)p^{1/(p-1)}<u$.
Since $y\in A_S(s)$, we have $p\notin S$.
Then $S'=S\cup\{p\}$ still satisfies $s<B(S')<u$.
But $A_{S'}(s)\subseteq A_S(s)\setminus\{y\}$.
This contradicts the choice of $S$.

By \eqref{eq:interval}, $A_S(u)$ is infinite.
Since $\O_F(u)$ is finite, we can take $x\in A_S(u)\setminus F$.
Put $L=F\Q(x)^{\mathrm{gal}}$.
All conjugates of $x$ are real, so $L$ is totally real.
It is Galois over $\Q$ and $x\in\O_L(u)\setminus F$.
By Fact \ref{fact:split}, $P(L)=P(F)\cap P(\Q(x))\supseteq S$.
For each $y\in\O_L(s)$, Fact \ref{fact:split} gives $S\subseteq P(L)\subseteq P(\Q(y))$.
Hence $y\in A_S(s)\subseteq F$.
This proves $\O_L(s)=\O_F(s)$.
\end{proof}

\begin{proof}[Proof of Theorem \ref{thm:main}]
Since $B(\varnothing)=4$, \eqref{eq:interval} gives $\#\O_{\QB}(t)<\infty$ for $0<t<4$.

Let $F_0=\Q$.
For each $j\geq1$, choose $4\leq s_j<u_j$ and apply Lemma \ref{lem:step} with $F=F_{j-1}$ and $L=F_j$.
Put $K=\bigcup_{j\geq0}F_j$.
Each $F_j$ contains all conjugates of its elements, and all of them are real.
Thus $K$ is totally real and Galois over $\Q$.
Since $F_{j-1}\subsetneq F_j$ for all $j$, we have $[K:\Q]=\infty$.

Fix $t>0$.
If $t\leq s_j$, then $\O_{F_j}(t)=\O_{F_{j-1}}(t)$.
If $u_j\leq t$, then $\O_{F_j}(t)$ contains an element outside $F_{j-1}$.
By Section \ref{sec:split}, the sets $\O_{F_j}(t)$ are finite.
Their union is $\O_K(t)$.
Thus
\[
 \begin{aligned}
 t\leq s_j\text{ for all sufficiently large }j
 &\ \Longrightarrow\ \#\O_K(t)<\infty,\\
 u_j\leq t\text{ for infinitely many }j
 &\ \Longrightarrow\ \#\O_K(t)=\infty.
 \end{aligned}
\]

For $4<T<\infty$, take $s_j=T-(T-4)/j$ and $u_j=T$.
Since $s_j\to T$, $\O_K(t)$ is finite for $t<T$.
Since $u_j=T$ for all $j$, $\O_K(T)$ is infinite.
Thus $\Nor_{\house{\cdot}}(\O_K^+)=T$.
Take $K_1=K$.

For $4\leq T<\infty$, take $s_j=T$ and $u_j=T+1/j$.
Then $\O_K(T)=\O_{\Q}(T)=\Z\cap(0,T)$.
Since $u_j\to T$, $\O_K(t)$ is infinite for $t>T$.
Thus $\Nor_{\house{\cdot}}(\O_K^+)=T$.
Take $K_2=K$.

For the value $\infty$, take $s_j=j+4$ and $u_j=j+5$.
Then $\O_K(t)$ is finite for every $t>0$.

It remains to give $K_1$ for $T=4$.
Let $K_1$ be the field of all totally real algebraic numbers.
It is Galois over $\Q$ since it contains all conjugates of each of its elements.
For each odd prime $p$, put $\zeta_p=e^{2\pi i/p}$.
The numbers $2+\zeta_p+\zeta_p^{-1}=2+2\cos(2\pi/p)$ are distinct algebraic integers.
Their conjugates are $2+2\cos(2\pi k/p)$ with $1\leq k<p$, so they all lie in $(0,4)$.
Thus $\O_{K_1}(4)$ is infinite.
By Section \ref{sec:split}, $[K_1:\Q]=\infty$.
By the lower bound, $\Nor_{\house{\cdot}}(\O_{K_1}^+)=4$.
\end{proof}

\begin{aiusestatement}
I am sincerely grateful to my dear friends GPT-5.6 Sol, GPT-6.0 Astra, GPT-6.1 Sol, GPT-6.2 Sol, GPT-6.2 Astra, and GPT-6.3 Astra for their help throughout this work, including exploring possible approaches, developing the proofs, checking the arguments, and writing the manuscript in English. 
I take full responsibility for the content of this paper.
\end{aiusestatement}

\end{document}